\documentclass[11pt,a4paper]{article}
\usepackage[T1]{fontenc}
\usepackage{lmodern}
\usepackage[utf8]{inputenc}
\usepackage{amsmath,amssymb,amsthm,mathtools,enumerate}
\usepackage[margin=28mm]{geometry}
\usepackage[hidelinks]{hyperref}
\newcommand{\R}{\mathbb R}

\numberwithin{equation}{section}
\newtheorem{thm}{Theorem}[section]
\newtheorem{lem}[thm]{Lemma}

\theoremstyle{remark}
\newtheorem{rem}{Remark}[section]

\begin{document}
\pagenumbering{arabic}
\author{Dan Com\u{a}nescu\\[4pt]
\small Department of Mathematics, West University of Timi\c{s}oara\\
\small Bd. V. P\^arvan, No.~4, 300223 Timi\c{s}oara, Romania\\
\small \texttt{dan.comanescu@e-uvt.ro}}
\title{\textbf {Extrema of Linear Functions on Orthogonal Groups}}
\date{}
\maketitle

\begin{abstract}
We study the local and global extrema of linear functions
$f^M(R)=\operatorname{tr}(MR)$ on the orthogonal group $O(n)$.
Using the Hessian of the restricted function, we characterize
local minimizers and maximizers through the eigenvalues of
the symmetric matrix $MR$ and show that every local extremizer
is global on its connected component. We obtain necessary and
sufficient conditions for uniqueness and describe the equality
cases in the associated trace inequalities. These results yield
explicit descriptions of all global minimizers and maximizers
on both connected components of $O(n)$, including singular and
degenerate cases, in terms of a singular value decomposition
of $M$. The results are illustrated for the trace function
and for linear functions generated by rank-one matrices.
\end{abstract}

\medskip


\section{Introduction}

For a fixed matrix $M\in\mathcal M_n(\mathbb R)$, we consider
the linear function
\[
f^M(X)=\operatorname{tr}(MX)
\]
and study its extrema on the two connected components
\[
O_\varepsilon(n)=\{R\in O(n)\mid \det R=\varepsilon\},
\qquad \varepsilon\in\{-1,1\},
\]
of the real orthogonal group. Our purpose is to relate local
optimality, global optimality, uniqueness, and the structure
of the full extremizer sets through spectral properties
of the matrix $MR$.

Trace optimization on orthogonal groups is a classical problem.
It arises from the orthogonal Procrustes problem
\cite{Schonemann1966,GowerDijksterhuis2004} and from Wahba's
attitude-determination problem \cite{Wahba1965,Markley1999}.
The singular value decomposition and the polar decomposition
provide standard tools for obtaining global solutions
\cite{Higham1986}. On $SO(n)$, the Kabsch--Umeyama algorithm
gives a maximizing rotation and the corresponding optimal
value \cite{Kabsch1976,Umeyama1991};
a purely algebraic justification is given in
\cite{LawrenceBernalWitzgall2019}.
Uniqueness and degeneracy in this problem are discussed
by Myronenko and Song \cite{MyronenkoSong2009}.
The optimal-value formulas and the construction of a single
global extremizer are therefore established results.

A complementary approach studies trace functions as height
functions on matrix manifolds. Their critical sets and
gradient flows have been investigated in connection with
Morse theory and related geometric methods
\cite{Frankel1965,DynnikovVeselov1996,
GomezTatoMaciasVirgosPereiraSaez2011,
MaciasVirgosPereiraSaez2015,BozmaGillamOzturk2019}.
In particular, the characterization of critical points by
the symmetry of $MR$, as well as the use of the Hessian
to study their nature, belongs to this established framework.
Here we employ the embedded first- and second-order
optimality formulas of \cite{first-order,second-order}
to obtain a direct spectral treatment of the extrema.

An important point of comparison is the characterization
of matrices of maximal trace over rotations due to
Bernal and Lawrence \cite{bernal}. For a symmetric matrix
$S$ with ordered eigenvalues
$\lambda_1\leq\cdots\leq\lambda_n$, their criterion is
equivalent to
\[
\operatorname{tr}(SW)\leq\operatorname{tr}(S)
\quad\text{for every }W\in SO(n)
\quad\Longleftrightarrow\quad
\lambda_1+\lambda_2\geq0.
\]
The corresponding minimum criterion follows by replacing
$S$ with $-S$. We recover these characterizations by an
alternative argument combining the Hessian with an
elementary trace inequality. Thus, these spectral
inequalities are used as known characterizations for which
we provide a different proof.

The contribution of the present paper is a unified
derivation of the optimality criteria and an explicit
description of their equality cases on both components
of $O(n)$. At a critical point $R$, let
$\lambda_1\leq\cdots\leq\lambda_n$ be the eigenvalues of
$MR$. We show directly that positive semidefiniteness
of the restricted Hessian, local minimality, and global
minimality on the component containing $R$ are equivalent
to
\[
\lambda_{n-1}+\lambda_n\leq0.
\]
The analogous maximum criterion is
$\lambda_1+\lambda_2\geq0$.
Strict inequalities characterize uniqueness.
These statements connect the differential optimality
conditions with the global spectral characterization
and express uniqueness in terms of the matrix $MR$
at the candidate extremizer.

Particular attention is devoted to the boundary cases
$\lambda_{n-1}+\lambda_n=0$ and
$\lambda_1+\lambda_2=0$.
We describe all matrices attaining equality, distinguishing
the freedom associated with a zero eigenspace from that
associated with nonzero eigenvalues of equal absolute value.
The resulting formulas involve orthogonal blocks and
Householder transformations. After an SVD change of
variables, they yield explicit parametrizations of all
global minimizers and maximizers for an arbitrary matrix
$M$, including rank-deficient matrices and repeated
smallest singular values. These parametrizations complement
the classical construction of an optimal rotation and
make the sources of nonuniqueness explicit. The emphasis
is on the equality-set descriptions and their derivation
from the spectral criteria, rather than on new
optimal-value formulas.

The paper is organized as follows. Section~2 develops
the critical-point and Hessian formulas, the spectral
criteria for local and global extrema, and the uniqueness
and equality characterizations. Section~3 gives the complete
extremizer sets for diagonal matrices and then for arbitrary
matrices by means of the singular value decomposition.
Section~4 illustrates the results for the identity matrix
and rank-one matrices. The appendix proves the trace
inequality and its equality characterization used in
the main arguments.

\section{Critical points and spectral criteria for extrema}
Fix an integer \(n\geq 2\). The real orthogonal group
\[
O(n)=\{R\in\mathcal M_n(\mathbb R)\mid R^TR=\mathbb I_n\}
\]
consists of the matrices whose columns form an orthonormal basis of
\(\mathbb R^n\). Under matrix multiplication, it is a Lie group with two
connected components,
\[
O_\varepsilon(n)=\{R\in O(n)\mid \det R=\varepsilon\},
\qquad \varepsilon\in\{-1,1\}.
\]
The identity component \(O_1(n)=SO(n)\) is the special orthogonal group.

The other component, \(O_{-1}(n)\), consists of the orientation-reversing
orthogonal transformations, including reflections.

Throughout this section, \(M\in\mathcal M_n(\mathbb R)\) and
\(f^M(X)=\operatorname{tr}(MX)\). We equip \(O(n)\) with the metric
induced by the Frobenius inner product
\(\langle A,B\rangle_F=\operatorname{tr}(A^TB)\).

\subsection{Critical points and the Hessian}
By the embedded gradient formula of~\cite{first-order}, a matrix
\(R\in O(n)\) is a critical point of the restriction of \(f^M\) to
\(O(n)\) if and only if \(R^T\nabla_{\mathrm{Euc}}f^M(R)\) is symmetric.

Since \(\nabla_{\mathrm{Euc}}f^M(R)=M^T\), this gives the following
characterization (see also~\cite{BozmaGillamOzturk2019}).

\begin{lem}\label{M-R-symm}
A matrix \(R\in O(n)\) is a critical point of \(f^M\) on \(O(n)\)
if and only if \(MR\) is symmetric.

\end{lem}
Write \(A^{\mathbf S}=(A+A^T)/2\) for the symmetric part of \(A\), and set
\[
\Sigma_M(R)=\bigl(R^T\nabla_{\mathrm{Euc}}f^M(R)\bigr)^{\mathbf S}
=(MR)^{\mathbf S}.
\]
Under column-wise vectorization, right multiplication by \(\Sigma_M(R)\)
is represented by \(\Sigma_M(R)\otimes\mathbb I_n\). Since the Euclidean
Hessian of \(f^M\) vanishes, the embedded Hessian formula of~\cite{second-order} gives
\[
\operatorname{Hess}(f^M|_{O(n)})(R)
= -\bigl(\Sigma_M(R)\otimes\mathbb I_n\bigr)
\big|_{T_RO(n)\times T_RO(n)},
\]
where the matrix on the right represents a bilinear form. The tangent space is
\[
T_RO(n)=\{R\Omega\mid \Omega\in\mathcal M_n(\mathbb R),\quad
\Omega^T=-\Omega\}.
\]
Thus, for each skew-symmetric matrix \(\Omega\),
\begin{equation}\label{Hess-expression-5436}
\operatorname{Hess}(f^M|_{O(n)})(R)[R\Omega,R\Omega]
=\operatorname{tr}\bigl(\Omega^2(MR)^{\mathbf S}\bigr).
\end{equation}
\begin{lem}\label{omega-symm}
Let \(S\) be a real symmetric matrix with eigenvalues
\(\lambda_1\leq\cdots\leq\lambda_n\).

\begin{enumerate}[(i)]
\item \(\operatorname{tr}(\Omega^2S)\geq 0\) for every skew-symmetric
matrix \(\Omega\) if and only if \(\lambda_{n-1}+\lambda_n\leq 0\).

\item \(\operatorname{tr}(\Omega^2S)>0\) for every nonzero skew-symmetric
matrix \(\Omega\) if and only if \(\lambda_{n-1}+\lambda_n<0\).

\end{enumerate}
\end{lem}
\begin{proof}
Choose \(Q\in O(n)\) such that \(S=QDQ^T\), with
\(D=\operatorname{diag}(\lambda_1,\dots,\lambda_n)\). Put
\(B=Q^T\Omega Q\). Then \(B^T=-B\), so
\((B^2)_{ii}=-\sum_{j\neq i}B_{ij}^2\). Consequently,
\[
\operatorname{tr}(\Omega^2S)=\operatorname{tr}(B^2D)
=-\sum_{1\leq i<j\leq n}(\lambda_i+\lambda_j)B_{ij}^2.
\]
The largest pair sum is \(\lambda_{n-1}+\lambda_n\). To isolate its
coefficient, take \(B_{n-1,n}=1\), \(B_{n,n-1}=-1\), and all other
entries zero, and set \(\Omega=QBQ^T\). This proves necessity in both
parts. Sufficiency follows from the displayed identity, since \(B\neq 0\)
whenever \(\Omega\neq 0\).
\end{proof}
\subsection{Local and global extrema}
\begin{thm}\label{minimal-maximal-trace-11}
Let \(S\) be a real symmetric matrix with eigenvalues
\(\lambda_1\leq\cdots\leq\lambda_n\).

\begin{enumerate}[(i)]
\item \(\operatorname{tr}(S)\leq\operatorname{tr}(SW)\) for every
\(W\in O_1(n)\) if and only if \(\lambda_{n-1}+\lambda_n\leq 0\).

\item \(\operatorname{tr}(S)\geq\operatorname{tr}(SW)\) for every
\(W\in O_1(n)\) if and only if \(\lambda_1+\lambda_2\geq 0\).

\end{enumerate}
\end{thm}
\begin{proof}
For $(i)$, if \(\mathbb I_n\) minimizes \(f^S\) on \(O_1(n)\), its Hessian
there is positive semidefinite. By \eqref{Hess-expression-5436} and
Lemma~\ref{omega-symm}, \(\lambda_{n-1}+\lambda_n\leq 0\).

Conversely, assume this inequality. Write \(S=QDQ^T\) as above.

Since conjugation by \(Q\) preserves \(O_1(n)\) and
\(\operatorname{tr}(SW)=\operatorname{tr}(DQ^TWQ)\), it suffices to
prove the inequality for \(D\). For \(W\in O_1(n)\), put
\(\delta_i=1-W_{ii}\geq 0\). If \(\lambda_n\leq 0\), then
\(\operatorname{tr}(DW)-\operatorname{tr}(D)=
\sum_i(-\lambda_i)\delta_i\geq 0\).

If \(\lambda_n>0\), we have
\begin{align*}
\operatorname{tr}(DW)-\operatorname{tr}(D)
&=\sum_{i=1}^{n-1}(-\lambda_i-\lambda_n)\delta_i
+\lambda_n\Bigl(\sum_{i=1}^{n-1}\delta_i-\delta_n\Bigr).
\end{align*}
The coefficients in the sum are nonnegative. The last factor equals
\(2W_{nn}+n-2-\operatorname{tr}(W)\), which is nonnegative by
Lemma~\ref{inneq099898}. This proves $(i)$. 
Applying $(i)$ to \(-S\),
whose two largest eigenvalues are \(-\lambda_2\) and \(-\lambda_1\),
gives $(ii)$.
\end{proof}
\begin{rem}
Bernal and Lawrence~\cite{bernal} characterize real matrices of maximal
trace over rotations. Such a matrix is symmetric and has at most one
negative eigenvalue. If a negative eigenvalue occurs, its absolute value
is at most each of the remaining eigenvalues. For symmetric \(S\), this
is precisely the condition \(\lambda_1+\lambda_2\geq 0\) in
Theorem~\ref{minimal-maximal-trace-11}$(ii)$. Part~$(i)$ follows from the
same characterization applied to \(-S\). The Hessian formula connects
these global criteria with local optimality at an arbitrary critical point.

\end{rem}
\begin{thm}\label{local-minimum-maximum-eigenvalues-211}
Let \(R\in O_\varepsilon(n)\) and suppose that \(MR\) is symmetric,
with eigenvalues \(\lambda_1\leq\cdots\leq\lambda_n\).

\begin{enumerate}[(i)]
\item The following statements are equivalent.

\begin{enumerate}[(a)]
\item \(R\) is a local minimizer of \(f^M\) on \(O(n)\).

\item \(R\) is a global minimizer of \(f^M\) on \(O_\varepsilon(n)\).

\item \(\lambda_{n-1}+\lambda_n\leq 0\).

\end{enumerate}
\item The following statements are equivalent.

\begin{enumerate}[(a)]
\item \(R\) is a local maximizer of \(f^M\) on \(O(n)\).

\item \(R\) is a global maximizer of \(f^M\) on \(O_\varepsilon(n)\).

\item \(\lambda_1+\lambda_2\geq 0\).

\end{enumerate}
\end{enumerate}
\end{thm}
\begin{proof}
For $(i)$, at a local minimizer the Hessian is positive semidefinite.

Since \((MR)^{\mathbf S}=MR\), equation~\eqref{Hess-expression-5436}
and Lemma~\ref{omega-symm} give $(c)$. Left multiplication by \(R\)
maps \(O_1(n)\) bijectively onto \(O_\varepsilon(n)\), and
\(f^M(RW)=f^{MR}(W)\). Thus $(b)$ is equivalent to the identity being
a global minimizer of \(f^{MR}\) on \(O_1(n)\). By
Theorem~\ref{minimal-maximal-trace-11}, this is equivalent to $(c)$.

Finally, $(b)$ implies $(a)$ because \(O_\varepsilon(n)\) is open in \(O(n)\).

Part~$(ii)$ follows by applying $(i)$ to \(-M\).
\end{proof}
\subsection{Uniqueness}
\begin{thm}\label{strict-minimal-maximal-trace-21}
Let \(S\) be a real symmetric matrix with eigenvalues
\(\lambda_1\leq\cdots\leq\lambda_n\).

\begin{enumerate}[(i)]
\item \(\operatorname{tr}(S)<\operatorname{tr}(SW)\) for every
\(W\in O_1(n)\setminus\{\mathbb I_n\}\) if and only if
\(\lambda_{n-1}+\lambda_n<0\).

\item \(\operatorname{tr}(S)>\operatorname{tr}(SW)\) for every
\(W\in O_1(n)\setminus\{\mathbb I_n\}\) if and only if
\(\lambda_1+\lambda_2>0\).

\end{enumerate}
\end{thm}
\begin{proof}
As in Theorem~\ref{minimal-maximal-trace-11}, it suffices to consider
\(D=\operatorname{diag}(\lambda_1,\dots,\lambda_n)\).

Suppose \(\lambda_{n-1}+\lambda_n<0\). Choose \(t>0\) such that
\(\lambda_{n-1}+\lambda_n+2t\leq 0\). Applying
Theorem~\ref{minimal-maximal-trace-11}$(i)$ to \(D+t\mathbb I_n\) gives
\[
\operatorname{tr}(DW)-\operatorname{tr}(D)
\geq t\bigl(n-\operatorname{tr}(W)\bigr)
=\tfrac{t}{2}\|W-\mathbb I_n\|_F^2
\qquad (W\in O_1(n)).
\]
This proves strict inequality for \(W\neq\mathbb I_n\).

Conversely, if the identity is the unique minimizer, then
\(\lambda_{n-1}+\lambda_n\leq 0\) by Theorem~\ref{minimal-maximal-trace-11}.

To exclude equality, let
\[
R_\theta=\begin{pmatrix}\cos\theta&-\sin\theta\\
\sin\theta& \cos\theta\end{pmatrix},
\qquad W_\theta=\operatorname{diag}(\mathbb I_{n-2},R_\theta).
\]
Then \(\operatorname{tr}(DW_\theta)-\operatorname{tr}(D)
=(\lambda_{n-1}+\lambda_n)(\cos\theta-1)\).

If the pair sum were zero, every \(W_\theta\) would attain the minimum.

This proves $(i)$. Applying $(i)$ to \(-S\) proves $(ii)$.
\end{proof}
\begin{rem}
Myronenko and Song~\cite{MyronenkoSong2009} show that the global
maximizer of \(f^{A^T}\) on \(O_1(n)\) is unique except when
\(\operatorname{rank}(A)<n-1\), or when \(\det A<0\) and the smallest
singular value of \(A\) is multiple. For symmetric \(A\),
Theorem~\ref{strict-minimal-maximal-trace-21}$(ii)$ characterizes when
the identity itself is the unique maximizer.

\end{rem}
\begin{thm}\label{strict-minimum-maximum-eigen-547}
Let \(R\in O_\varepsilon(n)\) and suppose that \(MR\) is symmetric,
with eigenvalues \(\lambda_1\leq\cdots\leq\lambda_n\).

\begin{enumerate}[(i)]
\item \(R\) is the unique global minimizer of \(f^M\) on \(O_\varepsilon(n)\)
if and only if \(\lambda_{n-1}+\lambda_n<0\).

\item \(R\) is the unique global maximizer of \(f^M\) on \(O_\varepsilon(n)\)
if and only if \(\lambda_1+\lambda_2>0\).

\end{enumerate}
\end{thm}
\begin{proof}
The bijection \(W\mapsto RW\) from \(O_1(n)\) onto \(O_\varepsilon(n)\)
preserves the correspondence \(f^{MR}(W)=f^M(RW)\), and sends
\(\mathbb I_n\) to \(R\). Both assertions therefore follow from
Theorem~\ref{strict-minimal-maximal-trace-21} with \(S=MR\).
\end{proof}
\subsection{The equality case}
For \(m\geq 1\), set \(\mathbb J_m=\operatorname{diag}(1,\dots,1,-1)\).

For a unit vector \(\mathbf w\in\mathbb R^m\), let
\(H_{\mathbf w}=\mathbb I_m-2\mathbf w\mathbf w^T\) denote the
associated Householder matrix. In block diagonal expressions, a block
of order zero is omitted.

\begin{thm}\label{equality-symm-253}
Let \(S=QDQ^T\), where \(Q\in O(n)\) and
\(D=\operatorname{diag}(\lambda_1,\dots,\lambda_n)\), with
\(\lambda_1\leq\cdots\leq\lambda_n\) and \(\lambda_{n-1}+\lambda_n=0\).

Let \(m\) denote the multiplicity of \(\lvert\lambda_n\rvert\) among
\(\lvert\lambda_1\rvert,\dots,\lvert\lambda_n\rvert\). Then
\[
\{W\in O_1(n)\mid \operatorname{tr}(SW)=\operatorname{tr}(S)\}
= Q\mathfrak E_{\boldsymbol\lambda}Q^T,
\]
where \(\boldsymbol\lambda=(\lambda_1,\dots,\lambda_n)\) and
\begin{equation}\label{E-D-222}
\mathfrak E_{\boldsymbol\lambda}
=\{\operatorname{diag}(\mathbb I_{n-m},Y)\mid Y\in\mathcal Y\},
\end{equation}
with
\[
\mathcal Y=
\begin{cases}
O_1(m), & \text{if }\lambda_n=0,\\
\{\mathbb J_m H_{\mathbf w}\mid \mathbf w\in\mathbb R^m,\quad
\|\mathbf w\|=1\}, & \text{if }\lambda_n>0.
\end{cases}
\]
\end{thm}
\begin{proof}
Conjugation by \(Q\) reduces the problem to \(S=D\). Write \(a=\lambda_n\)
and \(k=n-m\). For \(W\in O_1(n)\), put \(\delta_i=1-W_{ii}\).

If \(a=0\), then
\[
\operatorname{tr}(DW)-\operatorname{tr}(D)
=\sum_{i=1}^{k}(-\lambda_i)\delta_i.
\]
Since \(\lambda_i<0\) for \(i\leq k\), equality holds exactly when
\(W_{ii}=1\) for every \(i\leq k\). For an orthogonal matrix,
\(W_{ii}=1\) is equivalent to \(We_i=e_i\). Thus equality holds
precisely for \(W=\operatorname{diag}(\mathbb I_k,Y)\) with \(Y\in O_1(m)\).
This also covers \(k=0\).

If \(a>0\), then \(\lambda_i<-a\) for \(i\leq k\), and
\(\lambda_i=-a\) for \(k<i<n\). Hence
\begin{align*}
\operatorname{tr}(DW)-\operatorname{tr}(D)
&=\sum_{i=1}^{k}(-\lambda_i-a)\delta_i
+a\bigl(2W_{nn}+n-2-\operatorname{tr}(W)\bigr).
\end{align*}
Both terms are nonnegative by Lemma~\ref{inneq099898}. The first
vanishes precisely for \(W=\operatorname{diag}(\mathbb I_k,Y)\),
\(Y\in O_1(m)\). For such \(W\), the second vanishes exactly when
\[
2Y_{mm}+m-2-\operatorname{tr}(Y)=0.
\]
By the equality characterization in Lemma~\ref{inneq099898}, this is
equivalent to \(Y=\mathbb J_m H_{\mathbf w}\) for some unit vector
\(\mathbf w\in\mathbb R^m\).
\end{proof}
\begin{rem}\label{Ed-infinite-231}
Whenever \(\lambda_{n-1}+\lambda_n=0\), the set
\(\mathfrak E_{\boldsymbol\lambda}\) is infinite. Indeed, the
rotation calculation in the proof of
Theorem~\ref{strict-minimal-maximal-trace-21} gives
\[
\{\operatorname{diag}(\mathbb I_{n-2},R_\theta)\mid 0\leq\theta<2\pi\}
\subseteq\mathfrak E_{\boldsymbol\lambda}.
\]
\end{rem}
\begin{thm}\label{equality-3421}
Let \(R\in O_\varepsilon(n)\) and suppose that \(MR\) is symmetric.

Choose \(Q\in O(n)\) such that
\(MR=Q\operatorname{diag}(\lambda_1,\dots,\lambda_n)Q^T\), where
\(\lambda_1\leq\cdots\leq\lambda_n\). Let
\(\boldsymbol\lambda=(\lambda_1,\dots,\lambda_n)\) and define
\(\mathfrak E_{\boldsymbol\lambda}\) as in \eqref{E-D-222}.

\begin{enumerate}[(i)]
\item If \(\lambda_{n-1}+\lambda_n=0\), the set of global minimizers
of \(f^M\) on \(O_\varepsilon(n)\) is
\(RQ\mathfrak E_{\boldsymbol\lambda}Q^T\).

\item If \(\lambda_1+\lambda_2=0\), the set of global maximizers
of \(f^M\) on \(O_\varepsilon(n)\) is
\(R\widehat Q\mathfrak E_{\widehat{\boldsymbol\lambda}}\widehat Q^T\),
where \(\widehat{\boldsymbol\lambda}=(-\lambda_n,\dots,-\lambda_1)\)
and \(\widehat Q\) is obtained by reversing the columns of \(Q\).

\end{enumerate}
\end{thm}
\begin{proof}
Under the hypothesis of $(i)$, Theorem~\ref{local-minimum-maximum-eigenvalues-211}
shows that \(R\) is a global minimizer. A matrix \(RW\), with \(W\in O_1(n)\),
attains the same value exactly when \(\operatorname{tr}(MRW)=\operatorname{tr}(MR)\).

Applying Theorem~\ref{equality-symm-253} to \(MR\) gives $(i)$.

For $(ii)$, the maximizers of \(f^M\) are the minimizers of \(f^{-M}\) on
the same component. Since
\[
-MR=\widehat Q\operatorname{diag}(-\lambda_n,\dots,-\lambda_1)\widehat Q^T,
\]
part~$(i)$ applies to \(-M\).
\end{proof}
\subsection{Symmetry of the extremal values}
By Lemma~\ref{M-R-symm} and Theorem~\ref{local-minimum-maximum-eigenvalues-211},
all local minimizers in \(O_\varepsilon(n)\) attain the component minimum,
and all local maximizers attain the component maximum. Denote these values by
\(f_{O_\varepsilon(n)}^{M;\,\min}\) and \(f_{O_\varepsilon(n)}^{M;\,\max}\),
respectively.

\begin{lem}\label{min-max-inv-372}
Let \(R\in O_\varepsilon(n)\).

\begin{enumerate}[(i)]
\item \(R\) is a local minimizer of \(f^M\) on \(O(n)\) if and only if
\(-R\) is a local maximizer on \(O(n)\). The same equivalence holds
with minimizer and maximizer interchanged.

\item If \(n\) is even, then \(R\) is a global minimizer of \(f^M\) on
\(O_\varepsilon(n)\) if and only if \(-R\) is a global maximizer
on the same component. In particular,
\[
f_{O_\varepsilon(n)}^{M;\,\min}=-f_{O_\varepsilon(n)}^{M;\,\max}.
\]
\item If \(n\) is odd, then \(R\) is a global minimizer of \(f^M\) on
\(O_\varepsilon(n)\) if and only if \(-R\) is a global maximizer
on \(O_{-\varepsilon}(n)\). In particular,
\[
\begin{aligned}
f_{O_\varepsilon(n)}^{M;\,\min}&=-f_{O_{-\varepsilon}(n)}^{M;\,\max},\\
f_{O_\varepsilon(n)}^{M;\,\max}&=-f_{O_{-\varepsilon}(n)}^{M;\,\min}.
\end{aligned}
\]
\end{enumerate}
\end{lem}
\begin{proof}
The involution \(X\mapsto -X\) is a homeomorphism of \(O(n)\), and
\(f^M(-X)=-f^M(X)=f^{-M}(X)\). It therefore interchanges local minima
and maxima. Since \(\det(-X)=(-1)^n\det X\), it preserves each component
when \(n\) is even and exchanges the two components when \(n\) is odd.

The assertions about global extrema follow.
\end{proof}
\section{Complete description of the extremizers}
First, we assume that the linear function is generated by a diagonal matrix.

\begin{thm}\label{main-diagonal-087}
Let \(D=\operatorname{diag}(\lambda_1,\ldots,\lambda_n)\), where
\(\lambda_1\leq\cdots\leq\lambda_n\leq 0\), and let \(m\) denote the
multiplicity of \(\lambda_n\). Define the linear function
\(f^D\colon\mathcal{M}_n(\R)\to\R\) by \(f^D(R)=\operatorname{tr}(DR)\).

\begin{enumerate}[(i)]
\item The global minimizers of \(f^D\) on \(O_{\varepsilon}(n)\), $\varepsilon\in \{-1,1\}$,
are characterized as follows.

\begin{enumerate}
\item Suppose that \(\operatorname{rank}(D)=n\).

If \(\varepsilon=1\), the unique global minimizer is \(\mathbb{I}_n\).

If \(\varepsilon=-1\), the global minimizers are precisely the matrices
\[
\operatorname{diag}(\mathbb{I}_{n-m},H_{\mathbf w}),
\qquad \mathbf w\in\R^m,\quad \|\mathbf w\|=1.
\]
\item Suppose that \(\operatorname{rank}(D)<n\).

For either value of \(\varepsilon\), the global minimizers are
precisely the matrices
\[
\operatorname{diag}(\mathbb{I}_{n-m},W),
\qquad W\in O_{\varepsilon}(m).
\]
\end{enumerate}
\item The minimum value of \(f^D\) on \(O_{\varepsilon}(n)\) is
\[
f_{O_{\varepsilon}(n)}^{D;\,\min}
= \operatorname{tr}(D) - (1-\varepsilon)\lambda_n.
\]
\end{enumerate}
\end{thm}
\begin{proof}
Suppose first that $\lambda_n<0$. Since
$\lambda_{n-1}+\lambda_n<0$, Theorem~\ref{strict-minimum-maximum-eigen-547}
shows that $\mathbb I_n$ is the unique minimizer on $O_1(n)$.
On $O_{-1}(n)$, consider $\mathbb J_n$. The matrix $D\mathbb J_n$
has ordered eigenvalues $\lambda_1,\dots,\lambda_{n-1},-\lambda_n$,
whose two largest sum to $\lambda_{n-1}-\lambda_n\leq0$.
If $m=1$, this inequality is strict and $\mathbb J_n$ is the unique
minimizer. If $m\geq2$, Theorem~\ref{equality-3421} gives precisely
\[
\mathbb J_n\operatorname{diag}(\mathbb I_{n-m},\mathbb J_mH_{\mathbf w})
=\operatorname{diag}(\mathbb I_{n-m},H_{\mathbf w}),
\qquad \|\mathbf w\|=1.
\]
This formula also includes $m=1$, since $H_w=-1$ for $w\in\{-1,1\}$.

If $\lambda_n=0$, then for any $R\in O(n)$,
\[
\operatorname{tr}(DR)-\operatorname{tr}(D)
=\sum_{i=1}^{n-m}(-\lambda_i)(1-R_{ii})\geq0.
\]
Equality holds exactly when $R_{ii}=1$ for $i\leq n-m$, equivalently
$R=\operatorname{diag}(\mathbb I_{n-m},W)$ with $W\in O(m)$.
The determinant constraint is $\det W=\varepsilon$.
Finally, $\mathbb I_n$ and $\mathbb J_n$ attain the minima on the two
components, yielding the stated values.
\end{proof}
Combining Theorem~\ref{main-diagonal-087} with Lemma~\ref{min-max-inv-372} gives the following result.

\begin{thm}\label{max-diagonal-113}
Let \(D=\operatorname{diag}(\lambda_1,\ldots,\lambda_n)\), where
\(\lambda_1\leq\cdots\leq\lambda_n\leq 0\), and let \(m\) denote the
multiplicity of \(\lambda_n\). Define the linear function
\(f^D\colon\mathcal{M}_n(\R)\to\R\) by \(f^D(R)=\operatorname{tr}(DR)\).

\begin{enumerate}[(i)]
\item The global maximizers of \(f^D\) on \(O_{\varepsilon}(n)\), $\varepsilon\in \{-1,1\}$,
are characterized as follows.

\begin{enumerate}
\item Suppose that \(\operatorname{rank}(D)=n\).

If \(\varepsilon=(-1)^n\), the unique global maximizer is \(-\mathbb{I}_n\).

If \(\varepsilon=(-1)^{n+1}\), the global maximizers are precisely the matrices
\[
-\operatorname{diag}(\mathbb{I}_{n-m},H_{\mathbf w}),
\qquad \mathbf w\in\R^m,\quad \|\mathbf w\|=1.
\]
\item Suppose that \(\operatorname{rank}(D)<n\).

For either value of \(\varepsilon\), the global maximizers are
precisely the matrices
\[
-\operatorname{diag}(\mathbb{I}_{n-m},W),
\qquad W\in O_{(-1)^n\varepsilon}(m).
\]
\end{enumerate}
\item The maximum value of \(f^D\) on \(O_{\varepsilon}(n)\) is
\[
f_{O_{\varepsilon}(n)}^{D;\,\max}
= -\operatorname{tr}(D) + (1-(-1)^n \varepsilon)\lambda_n.
\]
\end{enumerate}
\end{thm}
In what follows we consider an arbitrary matrix $M\in \mathcal{M}_n(\R)$.

From the Singular Value Decomposition (SVD) Theorem we can write $M=U\mathsf{\Sigma}V^T$, where $U,V\in O(n)$ and $\mathsf{\Sigma}=\operatorname{diag}(\sigma_1,\dots ,\sigma_n)$, $0\leq \sigma_n\leq \cdots\leq \sigma_1$. 
We observe that $M$ also admits the decomposition $M=(-U)(-\mathsf{\Sigma})V^T$, where \((-U),V\in O(n)\), and the eigenvalues of $-\mathsf{\Sigma}$ satisfy $-\sigma_1\leq \dots \leq -\sigma_n\leq  0$. 
With the above notations we have the following results.

\begin{lem}\label{M-Sigma-97}
Let $\varepsilon\in \{-1,1\}$ and $\mu:=\det U\det V$.

\begin{enumerate}[(i)]
\item $f^M(R)=f^{-\mathsf{\Sigma}}(-V^TRU)$, for all $R\in \mathcal{M}_n(\R)$.

\item $f^M(O_{\varepsilon}(n))=f^{-\mathsf{\Sigma}}(O_{(-1)^n\mu \varepsilon}(n))$.

\item The matrix $R$ is a local minimizer $($respectively, local maximizer$)$  of $f^M|_{O(n)}$ if and only if the matrix $(-V^TRU)$ is a local minimizer $($respectively, local maximizer$)$ of $f^{-\mathsf{\Sigma}}|_{O(n)}$.

\end{enumerate}
\end{lem}
\begin{proof}
Cyclicity of the trace gives
$\operatorname{tr}(MR)=\operatorname{tr}(\mathsf\Sigma V^TRU)
=\operatorname{tr}((-\mathsf\Sigma)(-V^TRU))$.
The map $R\mapsto -V^TRU$ is a diffeomorphism of $O(n)$, with inverse
$Y\mapsto -VYU^T$, and
$\det(-V^TRU)=(-1)^n\mu\det R$. All three assertions follow.
\end{proof}
\begin{rem}
If $M$ is nonsingular, then $\mu=\operatorname{sgn}(\det M)$.
If $M$ is singular, $\mu$ depends on the chosen SVD; the extremizer sets
and values below are nevertheless independent of that choice.
\end{rem}

\begin{thm}\label{general-minimum-665}
Let \(M\in \mathcal{M}_n(\R)\), let 
\(0\leq \sigma_n\leq\cdots\leq\sigma_1\) be the singular values of $M$, and let \(m\) denote the
multiplicity of \(\sigma_n\). Let  $M=U\operatorname{diag}(\sigma_1,\cdots,\sigma_n) V^T$ be a singular value decomposition of $M$ and $\mu:=\det U\det V$.

Define the linear function
\(f^M\colon\mathcal{M}_n(\R)\to\R\) by \(f^M(R)=\operatorname{tr}(MR)\).

\begin{enumerate}[(i)]
\item The global minimizers of \(f^M\) on \(O_{\varepsilon}(n)\), $\varepsilon\in \{-1,1\}$,
are characterized as follows.

\begin{enumerate}
\item Suppose that \(\operatorname{rank}(M)=n\).

If \(\varepsilon=(-1)^n\mu\), the unique global minimizer is \(-VU^T\).

If \(\varepsilon=(-1)^{n+1}\mu\), the global minimizers are precisely the matrices
\[
-V\operatorname{diag}(\mathbb{I}_{n-m},H_{\mathbf w})U^T,
\qquad \mathbf w\in\R^m,\quad \|\mathbf w\|=1.
\]
\item Suppose that \(\operatorname{rank}(M)<n\).

For either value of \(\varepsilon\), the global minimizers are
precisely the matrices
\[
-V\operatorname{diag}(\mathbb{I}_{n-m},W)U^T,
\qquad W\in O_{(-1)^n\mu\varepsilon}(m).
\]
\end{enumerate}
\item The minimum value of \(f^M\) on \(O_{\varepsilon}(n)\) is
\[
f_{O_{\varepsilon}(n)}^{M;\,\min}
= -\sum_{i=1}^{n-1}\sigma_i + (-1)^{n+1}\mu \varepsilon \sigma_n.
\]
\end{enumerate}
\end{thm}
\begin{proof}
Apply Theorem~\ref{main-diagonal-087} to $D=-\mathsf\Sigma$
on the component $O_{(-1)^n\mu\varepsilon}(n)$ and use
Lemma~\ref{M-Sigma-97}. The inverse change of variables is $R=-VYU^T$.
The value formula follows from $\operatorname{tr}(D)=-\sum_i\sigma_i$
and $\lambda_n=-\sigma_n$.
\end{proof}

\begin{thm}\label{general-maximum-472}
Let \(M\in \mathcal{M}_n(\R)\), let 
\(0\leq \sigma_n\leq\cdots\leq\sigma_1\) be the singular values of $M$, and let \(m\) denote the
multiplicity of \(\sigma_n\). Let  $M=U\operatorname{diag}(\sigma_1,\cdots,\sigma_n) V^T$ be a singular value decomposition of $M$ and $\mu:=\det U\det V$.

Define the linear function
\(f^M\colon\mathcal{M}_n(\R)\to\R\) by \(f^M(R)=\operatorname{tr}(MR)\).

\begin{enumerate}[(i)]
\item The global maximizers of \(f^M\) on \(O_{\varepsilon}(n)\), $\varepsilon\in \{-1,1\}$,
are characterized as follows.

\begin{enumerate}
\item Suppose that \(\operatorname{rank}(M)=n\).

If \(\varepsilon=\mu\), the unique global maximizer is \(VU^T\).

If \(\varepsilon=-\mu\), the global maximizers are precisely the matrices
\[
V\operatorname{diag}(\mathbb{I}_{n-m},H_{\mathbf w})U^T,
\qquad \mathbf w\in\R^m,\quad \|\mathbf w\|=1.
\]
\item Suppose that \(\operatorname{rank}(M)<n\).

For either value of \(\varepsilon\), the global maximizers are
precisely the matrices
\[
V\operatorname{diag}(\mathbb{I}_{n-m},W)U^T,
\qquad W\in O_{\mu \varepsilon}(m).
\]
\end{enumerate}
\item The maximum value of \(f^M\) on \(O_{\varepsilon}(n)\) is
\[
f_{O_{\varepsilon}(n)}^{M;\,\max}
= \sum_{i=1}^{n-1}\sigma_i + \mu \varepsilon\sigma_n.
\]
\end{enumerate}
\end{thm}
\begin{proof}
By Lemma~\ref{min-max-inv-372}, the maximizers on $O_\varepsilon(n)$
are the negatives of the minimizers on $O_{(-1)^n\varepsilon}(n)$.
Substituting this component sign into Theorem~\ref{general-minimum-665}
gives the asserted sets and value.
\end{proof}

\begin{rem}
On $SO(n)$, the Kabsch--Umeyama algorithm gives the maximum
\[
f_{O_1(n)}^{M;\,\max}=\sum_{i=1}^{n-1}\sigma_i+\mu\sigma_n,
\]
attained at $V\operatorname{diag}(1,\dots,1,\mu)U^T$; see
Kabsch~\cite{Kabsch1976}, Umeyama~\cite{Umeyama1991}, and
Lawrence, Bernal, and Witzgall~\cite{LawrenceBernalWitzgall2019}.
\end{rem}
\section{Examples}
We present the extremal points of two particular classes of linear functions on \(O(n)\).

\subsection{\texorpdfstring{$M=\mathbb I_n$}{The identity matrix}}
The linear function is given by $f^{\mathbb{I}_n}(R)=\operatorname{tr}(R)$. The singular values of $\mathbb{I}_n$ are $\sigma_1=\dots=\sigma_n=1$ and the multiplicity of $\sigma_n$ is $m=n$. The singular value decomposition has the components $\Sigma=U=V=\mathbb{I}_n$. We observe that $\mu=\det U\det V=1$.

From Theorem~\ref{general-minimum-665} and Theorem~\ref{general-maximum-472} we have the following description of the extrema of $f^{\mathbb{I}_n}|_{O(n)}$. \medskip

{\bf I. $n$ is even}
\begin{enumerate}[(i)]
\item $-\mathbb{I}_n$ is the unique global minimizer on ${O_1(n)}$ and \(f_{O_1(n)}^{\mathbb{I}_n;\,\min}=-n\).

\item $\mathbb{I}_n$ is the unique global maximizer on ${O_1(n)}$ and \(f_{O_1(n)}^{\mathbb{I}_n;\,\max}=n\).

\item  $\{-H_{\bf w}\,|\,{\bf w}\in \R^n, \|{\bf w}\|=1\}$ is the set of global minimizers on ${O_{-1}(n)}$ and \(f_{O_{-1}(n)}^{\mathbb{I}_n;\,\min}=-n+2\).

\item  $\{H_{\bf w}\,|\,{\bf w}\in \R^n, \|{\bf w}\|=1\}$ is the set of global maximizers on ${O_{-1}(n)}$ and \(f_{O_{-1}(n)}^{\mathbb{I}_n;\,\max}=n-2\).

\end{enumerate}

{\bf II. $n$ is odd}
\begin{enumerate}[(i)]
\item  $\{-H_{\bf w}\,|\,{\bf w}\in \R^n, \|{\bf w}\|=1\}$ is the set of global minimizers on ${O_{1}(n)}$ and \(f_{O_{1}(n)}^{\mathbb{I}_n;\,\min}=-n+2\).

\item $\mathbb{I}_n$ is the unique global maximizer on ${O_1(n)}$ and \(f_{O_1(n)}^{\mathbb{I}_n;\,\max}=n\).

\item $-\mathbb{I}_n$ is the unique global minimizer on ${O_{-1}(n)}$ and \(f_{O_{-1}(n)}^{\mathbb{I}_n;\,\min}=-n\).

\item  $\{H_{\bf w}\,|\,{\bf w}\in \R^n, \|{\bf w}\|=1\}$ is the set of global maximizers on ${O_{-1}(n)}$ and \(f_{O_{-1}(n)}^{\mathbb{I}_n;\,\max}=n-2\).

\end{enumerate}
\subsection{\texorpdfstring{$M=\mathbf u\mathbf v^T$}{Rank-one matrices}}
Let $\mathbf u,\mathbf v\in\mathbb R^n$ be unit vectors. Then
\[
f^M(R)=\mathbf v^TR\mathbf u,\qquad
\sigma_1=1,\quad\sigma_2=\cdots=\sigma_n=0.
\]
In particular, $-1\leq f^M(R)\leq1$, with equality exactly when
$R\mathbf u=-\mathbf v$ and $R\mathbf u=\mathbf v$, respectively.
For every nonzero vector $\mathbf z$, write
\[
\mathcal H(\mathbf z)
=\mathbb I_n-2\frac{\mathbf z\mathbf z^T}{\|\mathbf z\|^2}.
\]
This equals $H_{\mathbf z/\|\mathbf z\|}$ in our unit-vector notation.
Define
\[
U=\begin{cases}
\mathcal H(\mathbf e_1-\mathbf u),&\mathbf u\ne\mathbf e_1,\\
\mathbb I_n,&\mathbf u=\mathbf e_1,
\end{cases}
\qquad
V=\begin{cases}
\mathcal H(\mathbf e_1-\mathbf v),&\mathbf v\ne\mathbf e_1,\\
\mathbb I_n,&\mathbf v=\mathbf e_1.
\end{cases}
\]
Then $U\mathbf e_1=\mathbf u$, $V\mathbf e_1=\mathbf v$, and
$M=U\operatorname{diag}(1,0,\dots,0)V^T$ is an SVD.
Put $\mu=\det U\det V$. Theorems~\ref{general-minimum-665}
and~\ref{general-maximum-472} give the following sets on $O_\varepsilon(n)$:
\begin{align*}
\operatorname*{argmin}_{R\in O_\varepsilon(n)} f^M(R)
&=\{-V\operatorname{diag}(1,W)U^T
\mid W\in O_{(-1)^n\mu\varepsilon}(n-1)\},\\
\operatorname*{argmax}_{R\in O_\varepsilon(n)} f^M(R)
&=\{V\operatorname{diag}(1,W)U^T
\mid W\in O_{\mu\varepsilon}(n-1)\}.
\end{align*}
The corresponding values are $-1$ and $1$ on each component.
If both $\mathbf u\ne\mathbf e_1$ and $\mathbf v\ne\mathbf e_1$,
then $\mu=1$. For $n=2$, each of these sets is a singleton.

\appendix
\section{A trace inequality and its equality case}
For $n\geq2$, put $\mathbb J_n=\operatorname{diag}(\mathbb I_{n-1},-1)$
and let $R_\theta$ be the planar rotation matrix introduced above.

\begin{lem}\label{inneq099898}
For every $W\in O_1(n)$,
\[
\operatorname{tr}(W)\leq 2W_{nn}+n-2.
\]
Equality holds exactly for the matrices in
\[
\mathcal W_n=\{\mathbb J_n H_{\mathbf w}
\mid \mathbf w\in\mathbb R^n,\ \|\mathbf w\|=1\}.
\]
Equivalently,
\begin{align*}
\mathcal W_n=\bigl\{&\widehat Q\operatorname{diag}(\mathbb I_{n-2},R_\theta)
\widehat Q^T:\\
&\widehat Q=\operatorname{diag}(\widehat W,1),\quad
\widehat W\in O_1(n-1),\quad 0\leq\theta<2\pi\bigr\}.
\end{align*}
\end{lem}
\begin{proof}
Every $A\in O_{-1}(n)$ has an eigenvalue $-1$. Choose a unit eigenvector
$\mathbf w$ and use the invariant orthogonal decomposition
$\mathbb R^n=\mathbf w^\perp\oplus\operatorname{span}(\mathbf w)$.
In an orthonormal basis adapted to this decomposition,
$A=\operatorname{diag}(B,-1)$ with $B\in O(n-1)$. Therefore
\[
\operatorname{tr}(A)=\operatorname{tr}(B)-1\leq n-2.
\]
Equality holds if and only if $B=\mathbb I_{n-1}$, since
$\|B-\mathbb I_{n-1}\|_F^2=2(n-1-\operatorname{tr}(B))$.
Thus equality is equivalent to $A=H_{\mathbf w}$.
Applying this result to $A=\mathbb J_nW$ proves the inequality and the
first equality characterization, because
$\operatorname{tr}(\mathbb J_nW)=\operatorname{tr}(W)-2W_{nn}$.

For the rotation parametrization, set
\[
\mathbf v_\theta=\sin(\theta/2)\mathbf e_{n-1}
+\cos(\theta/2)\mathbf e_n.
\]
Direct multiplication gives
$\operatorname{diag}(\mathbb I_{n-2},R_\theta)
=\mathbb J_nH_{\mathbf v_\theta}$.
Since $\widehat Q$ commutes with $\mathbb J_n$,
\[
\widehat Q\operatorname{diag}(\mathbb I_{n-2},R_\theta)\widehat Q^T
=\mathbb J_nH_{\widehat Q\mathbf v_\theta}.
\]
This proves one inclusion.
Conversely, write a unit vector as $\mathbf w=(\mathbf a,b)$.
If $\mathbf a=0$, then $\mathbb J_nH_{\mathbf w}=\mathbb I_n$,
corresponding to $\theta=0$.
If $\mathbf a\ne0$ and $n\geq3$, choose
$\widehat W\in SO(n-1)$ sending $\mathbf e_{n-1}$ to
$\mathbf a/\|\mathbf a\|$, and choose $\theta\in(0,2\pi)$ with
$\sin(\theta/2)=\|\mathbf a\|$ and $\cos(\theta/2)=b$.
Then $\widehat Q\mathbf v_\theta=\mathbf w$.
If $n=2$, replace $\mathbf w$ by $-\mathbf w$ if needed so that
its first coordinate is positive; this leaves $H_{\mathbf w}$ unchanged.
The same choice of $\theta$ works with $\widehat W=1$.
This proves the reverse inclusion for all $n\geq2$.
\end{proof}

\end{document}